\documentclass[12pt,reqno]{amsart}
\usepackage[margin=1in]{geometry}
\usepackage{amsmath,amssymb,amsthm,enumerate,mathrsfs,mathtools}
\usepackage[colorlinks=true,linkcolor=blue,citecolor=blue]{hyperref}

\theoremstyle{plain}
\newtheorem{lemma}{Lemma}[section]
\newtheorem{theorem}[lemma]{Theorem}
\newtheorem{corollary}[lemma]{Corollary}
\newtheorem{proposition}[lemma]{Proposition}
\theoremstyle{definition}
\newtheorem{definition}[lemma]{Definition}
\newtheorem{remark}[lemma]{Remark}
\newtheorem{example}[lemma]{Example}

\def\Ri{\mathcal R}
\def\C{\ensuremath{\mathscr C}}
\def\diam{\operatorname{diam}}
\def\eps{\varepsilon}
\def\R{\mathbb{R}}

\title[Stability and reconstruction for spaces with centers]{Homotopy stability and Vietoris--Rips reconstruction for spaces with centers}

\author{R. Komendarczyk}
\address{Mathematics Department, Tulane University, USA}
\email{rako@tulane.edu}

\begin{document}
\begin{abstract}
A metric space has $\lambda$-centers below $D_0$ if every finite set of diameter less than $D_0$ has a point within $\lambda$ times its diameter of all its
points, chosen so that centers of nested sets stay close; this is a weak form of Jung's theorem. Metric graphs ($\lambda=\frac12$), spaces with curvature
bounded above ($\lambda=\frac34$), and snowflakes have centers. We show that complete spaces with centers satisfy Hausmann's theorem, and prove
one abstract reconstruction theorem: a correspondence that controls distances at two scales gives a homotopy equivalence between the Vietoris--Rips complex of
the sample and the space, with both homotopy inverses explicit, without Whitehead's theorem and without dimension bounds. Consequences are
Gromov--Hausdorff homotopy stability below $\frac{1-\lambda}4D_0$ and finiteness of homotopy types in precompact families, recovering and extending earlier
results for curvature bounded above. For compact geodesic subspaces $X\subset\R^N$ sampled by $S$, we replace the large-scale distortion used in earlier
work by an additive parameter, the largest $(\eps,R)$-shortcut $\nu_R^\eps(X)$: how much a path through the $\eps$-thickening can beat a path in $X$. With the shortcut we prove that $\Ri^\eps_\beta(S)$, the Vietoris--Rips complex of $S$
with its $\eps$-path metric, is homotopy equivalent to $X$ for Hausdorff-close samples, and Euclidean homotopy stability.
\end{abstract}
\maketitle

\section{Introduction}

When are two metric spaces that are close in the Gromov--Hausdorff sense homotopy equivalent, and when does the
Vietoris--Rips complex of a sample recover the homotopy type of the space it samples? We answer both questions for spaces with \emph{centers}. A metric space has \emph{$\lambda$-centers below $D_0$} if every finite set $A$ of diameter $<D_0$ has a point within $\lambda\diam A$ of all
of $A$, chosen so that centers of nested sets are within $\lambda\diam A$ of each other (Definition~\ref{def:centers}). Metric graphs have them with
$\lambda=\frac12$, spaces with curvature $\le\kappa$ with $\lambda=\frac34$, CAT(0) spaces with $\lambda=\frac1{\sqrt2}$.

This note builds on the earlier paper \cite{KMajhiTran2025} of the author with S.~Majhi and W.~Tran, which proves Latschev-type reconstruction,
Gromov--Hausdorff homotopy stability and finiteness of homotopy types for compact spaces with curvature $\le\kappa$, and reconstruction from Euclidean
samples in terms of a large-scale distortion. The center condition isolates the properties of circumcenters used there
\cite[Section~3]{KMajhiTran2025}, and of the corresponding centers in metric graphs \cite{majhi2023vietoris}. The results below recover those of
\cite{KMajhiTran2025} (Examples~\ref{ex:KMT-app} and~\ref{ex:euclid-KMT}) and differ from them in four ways. The class is larger: any space with
centers, which includes metric graphs, CAT(0) spaces and snowflakes. Hausmann's theorem is proved from centers (Theorem~\ref{thm:hausmann}) rather than
taken as an input. Both homotopy inverses are explicit, so Whitehead's theorem and the finiteness it requires are not needed
(Remark~\ref{rem:no-whitehead}). For Euclidean samples the large-scale distortion is replaced by the additive shortcut, which gives weaker conditions
(Example~\ref{ex:T-branch}).

Our main abstract result,
Theorem~\ref{thm:main}, says that a correspondence between $X$ and any metric space $S$ that turns distances $\le a$ into distances $\le\beta$, and
distances $\le\beta$ into distances $\le b$, gives $\Ri_\beta(S)\simeq X$ when $\lambda b\le a$ and $b<D_0$. Both homotopy inverses are explicit; Whitehead's
theorem, finiteness of $S$ and the triangle inequality in $S$ are not used. The proof rests on Lemma~\ref{lem:barycenter-map}, on maps from the
barycentric subdivision, which extends \cite[Proposition~2.3]{majhi2023vietoris}: the complex need not be pure or of finite dimension, and the two maps
need not agree on vertices (Remark~\ref{rem:extra-assumptions}). Centers are placed at the vertices of a barycentric subdivision rather than
spread continuously, as Karcher means would be, because a weighted mean of two points can lie arbitrarily close to the farther one, which no $\lambda<1$ allows.
Iterated centers fill in whole simplices (Proposition~\ref{prop:realize}); from this we prove that complete spaces with centers satisfy Hausmann's theorem \cite{Hausmann1995}
(Theorem~\ref{thm:hausmann}), so no separate Hausmann-type input is needed.

\emph{Stability.} Consequences are Gromov--Hausdorff stability below $\frac{1-\lambda}4D_0$
(Corollary~\ref{cor:stability}) and finiteness of homotopy types in precompact families (Corollary~\ref{cor:finiteness}), without the dimension bounds of
Petersen's theorems \cite{Petersen1990} (Remark~\ref{rem:petersen}).

\emph{Euclidean samples.} Let $X\subset\R^N$ be a compact geodesic subspace and $S\subset\R^N$ a finite sample with small Hausdorff distance to $X$. Euclidean Vietoris--Rips complexes of $S$
need not recover the homotopy type of $X$, even for very dense samples, because points of $X$ that are far apart in $X$ may be close in $\R^N$. The remedy of
\cite{majhi2023vietoris, KMajhiTran2025, shadow} is to replace the Euclidean metric of $S$ by its $\eps$-path metric $d^\eps_S$ and to control how much shorter
paths become when they may leave $X$ by up to $\eps$. That control has been a \emph{large-scale distortion} $\delta^\eps_R(X)$, a supremum of ratios
$d^L_X/d^L_{X^\eps}$ over pairs at intrinsic distance $\ge R$ (Remark~\ref{rem:rest-dist}).

The error terms in these proofs are additive losses of length, not ratios. We therefore use the \emph{largest
$(\eps,R)$-shortcut}
\[
\nu^\eps_R(X)=\sup\big\{d^L_X(x,y)-d^L_{X^\eps}(x,y):\ d^L_{X^\eps}(x,y)\le R\big\}
\]
(Definition~\ref{def:shortcut}). It is bounded by the distortion (Remark~\ref{rem:rest-dist}), tends to $0$ with $\eps$ for every geodesic subspace that is compact in its length metric
(Lemma~\ref{lem:shortcut}), and leads to much weaker conditions: at a right-angle branch point of a graph, the shortcut condition
$\nu^\eps_{2\beta}(G)\le\beta/2$ used here for graphs holds for $\eps\le\beta/4$, while the ratio condition of \cite[Theorem~A]{KMajhiTran2025} needs
$\eps<\beta/216$ (Example~\ref{ex:T-branch}). It is measured in the thickening, not
with the jump metric $d^\eps_X$; Remark~\ref{rem:why-thickening} shows that the jump-metric version of the key estimate is false.

\emph{Euclidean results.} If $X$ has $\lambda$-centers below $D_0$ and $d_H(S,X)<\frac12\xi\eps$, then $\Ri^\eps_\beta(S)\simeq X$ as soon as
$\lambda(\beta+\xi\eps+\nu)\le(1-\xi)(\beta-\xi\eps)$ and $\beta+\xi\eps+\nu<D_0$, where $\nu=\nu^{(1+\xi)\eps/2}_{\beta+\xi\eps}(X)$ (Theorem~\ref{thm:euclid}).
The homotopy equivalence is induced by the nearest-point correspondence. For curvature $\le\kappa$ this is the analogue of
\cite[Theorem~A]{KMajhiTran2025}, with the same range of $\xi$ and the shortcut in place of the distortion (Example~\ref{ex:euclid-KMT}); for metric graphs it
needs only $d_H(S,G)<\eps/20$, $\eps\le\beta<\frac5{24}\ell(G)$ and $\nu^\eps_{2\beta}(G)\le\beta/2$ (Example~\ref{ex:euclid-graphs}). Two Hausdorff-close
subspaces with small shortcuts are homotopy equivalent (Corollary~\ref{cor:euclid-stability}).

\emph{Related work.} Hausmann \cite{Hausmann1995} proved $\Ri_\beta(X)\simeq X$ for closed Riemannian manifolds below a scale determined by their geometry,
and asked about spaces near them; Latschev \cite{Latschev2001} showed that metric spaces Gromov--Hausdorff close enough to a closed Riemannian manifold have
Vietoris--Rips complexes of its homotopy type, without explicit constants. Quantitative versions were proved for closed Riemannian manifolds
\cite{Majhi2023demystifying}, metric graphs \cite{majhi2023vietoris} and spaces with curvature bounded above \cite{KMajhiTran2025}; Theorem~\ref{thm:main}
recovers the last; for the second, see Remark~\ref{rem:majhi}. Metric thickenings replace the simplicial topology by optimal transport
\cite{AAF2018}, and satisfy an analogue of Hausmann's theorem below the reach \cite{AdamsMirth}. For Euclidean samples, most guarantees are stated in terms of the reach \cite{Federer1959} or, for more general compact sets, the $\mu$-reach
\cite{ChazalCohenSteinerLieutier2006}. Under a reach condition, homology and homotopy type are recovered by unions of balls \cite{NiyogiSmaleWeinberger2008}
and smooth manifolds are reconstructed from noisy samples \cite{ChazalLieutier2008}; under a $\mu$-reach condition, Vietoris--Rips and \v{C}ech complexes give
the homotopy type \cite{AttaliLieutierSalinas2013, KimEtAl2020}. The reach also controls the metric distortion of the embedding
\cite{BoissonnatLieutierWintraecken2019}. The reach vanishes at branch points, and the $\mu$-reach can vanish at cusps \cite{KMajhiTran2025}, while the shortcut tends to $0$ with $\eps$ for
every geodesic subspace that is compact in its length metric (Lemma~\ref{lem:shortcut}) and stays below $2\eps$ at a right-angle branch point (Example~\ref{ex:T-branch}). Further,
the shadow of a Rips complex of a planar sample was studied in \cite{ChambersEtAl}; metric graphs were reconstructed in \cite{Aanjaneya2011}, geodesic
subspaces with path metrics in \cite{fasy2022reconstruction}, and Euclidean graphs with shadows in \cite{shadow}. Persistence diagrams are stable under perturbations of the input
\cite{CohenSteinerEdelsbrunnerHarer2007}, and those of Vietoris--Rips filtrations under Gromov--Hausdorff perturbations \cite{ChazalDeSilvaOudot2014}; they
recover homology rather than the homotopy type. Homotopy finiteness and stability for Riemannian manifolds with lower curvature
bounds go back to \cite{GrovePetersen1988, Yamaguchi1988, GPW1990, Ferry1994}, and to Perelman's stability theorem for Alexandrov spaces
\cite{Perelman1991, Kapovitch2007}; for upper curvature bounds, see \cite{Kleiner1999, LytchakNagano2022}. Petersen's finiteness theorem \cite{Petersen1990}
is the closest to Corollary~\ref{cor:finiteness} (Remark~\ref{rem:petersen}).

\emph{Organization.} Section~\ref{sec:centers-examples} introduces centers and their examples; Section~\ref{sec:shortcut} the shortcut; Sections~\ref{sec:sd}--\ref{sec:recon}
the abstract theory; Section~\ref{sec:euclid} the Euclidean results; Section~\ref{sec:examples} the examples and consequences; Section~\ref{sec:subset} samples
inside the space.

\section{Centers}\label{sec:centers-examples}

For a metric space $(X,d)$ and $\beta>0$, the \emph{Vietoris--Rips complex} $\Ri_\beta(X)$ has as simplices the finite subsets of $X$ of diameter
$\le\beta$. A simplicial complex is a \emph{flag complex} if every finite set of vertices that are joined in pairs by edges spans a simplex;
Vietoris--Rips complexes are flag complexes.

\begin{definition}\label{def:centers}
Let $\frac12\le\lambda<1$ and $D_0>0$. A metric space $X$ has \emph{$\lambda$-centers below $D_0$} if to every finite non-empty set $A\subset X$
with $\diam(A)<D_0$ a point $c(A)\in X$ is assigned such that
\begin{enumerate}[(1)]
\item $d(c(A),a)\le\lambda\diam(A)$ for all $a\in A$, and
\item $d(c(A),c(B))\le\lambda\diam(A)$ for every non-empty $B\subset A$.
\end{enumerate}
\end{definition}

\begin{remark}\label{rem:lambda-half}
(1) gives $\lambda\ge\frac12$ as soon as $X$ has two points at distance $<D_0$. By (1), adding $c(A)$ to $A$ does not increase the diameter.
\end{remark}

\begin{example}[Metric graphs]\label{ex:graphs}
Let $G$ be a connected finite metric graph whose shortest cycle has length $\ell(G)$. By \cite[Propositions~2.4 and 2.5]{shadow}, $G$ has
$\frac12$-centers below $\ell(G)/3$.
\end{example}

\begin{example}[Spaces with curvature $\le\kappa$]\label{ex:KMT}
Let $X$ be a compact geodesic space with curvature $\le\kappa$, and let $\Delta(X)$ be as in \cite[(2)]{KMajhiTran2025}. By
\cite[Lemma~3.4]{KMajhiTran2025}, a finite set $A$ with $\diam(A)<\Delta(X)$ has a unique circumcenter $c(A)$, with $\mathrm{rad}(A)\le\frac34\diam(A)$,
and $d(c(A),c(B))\le\frac34\diam(A)$ for $B\subset A$. So $X$ has $\frac34$-centers below $\Delta(X)$.
\end{example}

\begin{example}[CAT(0) spaces]\label{ex:CAT0}
Let $X$ be a complete CAT(0) space. Every finite set $A\subset X$ has a unique circumcenter $c(A)$ \cite[Proposition~II.2.7]{BridsonHaefliger}, and
$\mathrm{rad}(A)\le\frac1{\sqrt2}\diam(A)$ by Jung's theorem for CAT(0) spaces \cite{LangSchroeder1997} (see \cite[Theorem~3.3]{KMajhiTran2025} with $\kappa=0$).
Let $B\subset A$, and let $C$ be the closed convex hull of $B$. The projection $\pi$ onto $C$ satisfies $d(\pi(z),y)\le d(z,y)$ for $y\in C$
\cite[Proposition~II.2.4(4)]{BridsonHaefliger}, so $\pi(c(B))$ is also a circumcenter of $B$, and $c(B)\in C$ by uniqueness. The closed ball of radius
$\mathrm{rad}(A)$ around $c(A)$ is convex and contains $B$, so it contains $C$, and $d(c(A),c(B))\le\mathrm{rad}(A)$. So $X$ has
$\frac1{\sqrt2}$-centers below every $D_0$.
\end{example}

\begin{example}[Snowflakes]\label{ex:snowflake}
Let $X$ have $\lambda$-centers below $D_0$, and let $0<\alpha<1$. The same assignment $A\mapsto c(A)$ gives $(X,d^\alpha)$ $\lambda^\alpha$-centers below
$D_0^\alpha$: both conditions of Definition~\ref{def:centers} are raised to the power $\alpha$, and the $d^\alpha$-diameter of $A$ is $\diam(A)^\alpha$. For
example, the snowflaked interval $([0,1],|x-y|^\alpha)$ has $2^{-\alpha}$-centers at every scale; for $\alpha=\log3/\log4$ it is bi-Lipschitz equivalent
to the von Koch curve \cite[Appendix~B.2]{Gromov2007}; the exponent is fixed by the Hausdorff dimension $\log4/\log3$ of the curve. The space
$(X,d^\alpha)$ has no non-constant rectifiable paths: if $\gamma$ is a path with $\gamma(0)\ne\gamma(1)$, a partition
$0=t_0<\dots<t_n=1$ with all $d(\gamma(t_i),\gamma(t_{i+1}))\le m$ has
$\sum_i d(\gamma(t_i),\gamma(t_{i+1}))^\alpha\ge m^{\alpha-1}d(\gamma(0),\gamma(1))$, which tends to $\infty$ as $m\to0$. So
Definition~\ref{def:centers} does not involve geodesics.
\end{example}

Any two points at distance $<D_0$ are joined by a path, built from iterated centers of pairs. For $\lambda=\frac12$ this is the construction of a
shortest path from midpoints in a complete space \cite[Theorem~2.4.16]{BuragoBuragoIvanov}; for $\lambda>\frac12$ the path is only H\"older.

\begin{proposition}[Paths]\label{prop:paths}
Let $X$ be complete with $\lambda$-centers below $D_0$, and let $x,y\in X$ with $D:=d(x,y)<D_0$. Then there is a path $\gamma:[0,1]\to X$ from $x$ to
$y$ such that, with $\theta:=\log(1/\lambda)/\log2$,
\[
d(\gamma(s),\gamma(t))\le\frac{(1+\lambda)D}{\lambda(1-\lambda)}\,|s-t|^\theta\qquad\text{and}\qquad
d(\gamma(t),x)\le\frac{\lambda}{1-\lambda}\,D\qquad\text{for all }s,t\in[0,1].
\]
In particular, $X$ is uniformly locally path connected: two points at distance $D<D_0$ are joined by a path of diameter
$\le\frac{2\lambda}{1-\lambda}D$.
\end{proposition}
The proof is in Appendix~\ref{app:paths}.

\begin{remark}[Spaces without centers]\label{rem:no-centers}
By Proposition~\ref{prop:paths}, Cantor sets, the topologist's sine curve and the Warsaw circle have no centers. Nor does the Hawaiian earring with its length metric, at any $D_0$. Take three equally spaced points on a loop of length $\ell<3D_0$; they have
diameter $\ell/3$. A point $c$ on that loop is at distance $\ge\ell/3$ from one of them, and a point $c$ off it is at distance $d(c,p)+d(p,a)$ from each
of them, $p$ being the wedge point; so no point is within $\lambda\ell/3$ of all three.
\end{remark}

\begin{proposition}[Realizing simplices]\label{prop:realize}
Let $X$ be complete with $\lambda$-centers below $D_0$. Let $K$ be a simplicial complex and $f$ a map from the vertices of $K$ to $X$ with
$\diam f(\sigma)<D_0$ for every simplex $\sigma$. Then $f$ extends to a continuous map $F:|K|\to X$ such that, for every simplex $\sigma$, $F$ on $|\sigma|$
depends only on $f$ on the vertices of $\sigma$, and
\[
d(F(p),f(v))\le\frac{\lambda}{1-\lambda}\,\diam f(\sigma)\qquad\text{for all }p\in|\sigma|\text{ and all vertices }v\text{ of }\sigma.
\]
\end{proposition}
\begin{proof}
We define $F$ on the vertices of $\operatorname{sd}^kK$ by induction on $k$. On $\operatorname{sd}^0K=K$, $F=f$. A vertex of $\operatorname{sd}^{k+1}K$ is the
barycenter of a simplex $\tau$ of $\operatorname{sd}^kK$; there put $F:=c(F(\tau))$, where $F(\tau)$ is the set of values of $F$ at the vertices of $\tau$.
This depends only on $\tau$. A vertex of $\operatorname{sd}^kK$ is also a vertex of $\operatorname{sd}^{k+1}K$, the barycenter of itself, and the two
definitions agree, since $c(\{x\})=x$ by Definition~\ref{def:centers}~(1).

Fix a simplex $\sigma$ of $K$ and put $D:=\diam f(\sigma)$. \emph{Every simplex $\tau$ of $\operatorname{sd}^kK$ in $|\sigma|$ has
$\diam F(\tau)\le\lambda^kD$.} For $k=0$ this is the definition of $D$. A simplex of $\operatorname{sd}^{k+1}K$ is a chain $\tau_0\subsetneq\dots\subsetneq\tau_j$
of simplices of $\operatorname{sd}^kK$, and its vertex values are the centers $c(F(\tau_i))$ of nested sets. By Definition~\ref{def:centers}~(2) two of them
are at distance $\le\lambda\diam F(\tau_j)\le\lambda^{k+1}D<D_0$, so all centers used are defined.

\emph{Distance to the vertices.} Let $\tau$ be a simplex of $\operatorname{sd}^kK$ in $|\sigma|$, $w$ a vertex of $\tau$, and $y$ a vertex of some
$\operatorname{sd}^mK$, $m\ge k$, lying in $|\tau|$. Put $\tau_k:=\tau$ and $z_k:=w$. For $k\le i<m$ let $z_{i+1}$ be the barycenter of $\tau_i$, and let
$\tau_{i+1}$ be a simplex of $\operatorname{sd}^{i+1}K$ in $|\tau_i|$ that contains $y$ and has $z_{i+1}$ as a vertex (a maximal simplex of
$\operatorname{sd}\tau_i$ containing $y$). Since $z_i$ is a vertex of $\tau_i$, Definition~\ref{def:centers}~(1) gives
$d(F(z_{i+1}),F(z_i))\le\lambda\diam F(\tau_i)\le\lambda^{i+1}D$. Both $y$ and $z_m$ are vertices of $\tau_m$, so
$d(F(y),F(z_m))\le\lambda^mD\le\frac{\lambda^{m+1}}{1-\lambda}D$, because $\lambda\ge\frac12$. Hence
\[
d(F(y),F(w))\le\sum_{i=k+1}^{m}\lambda^iD+\frac{\lambda^{m+1}}{1-\lambda}\,D=\frac{\lambda^{k+1}}{1-\lambda}\,D.
\]

\emph{Continuity.} Let $V$ be the set of vertices of all $\operatorname{sd}^mK$ that lie in $|\sigma|$; it is dense in $|\sigma|$, because the mesh of
$\operatorname{sd}^k\sigma$ tends to $0$. Given $k$, points of $|\sigma|$ closer than the Lebesgue number of the cover of $|\sigma|$ by the open stars of
the vertices of $\operatorname{sd}^k\sigma$ lie in two simplices of $\operatorname{sd}^k\sigma$ with a common vertex. For such points of $V$ the
previous step gives $d(F(p),F(q))\le4\lambda^{k+1}D/(1-\lambda)$. So $F$ is uniformly continuous on $V$, and, $X$ being complete, it extends continuously
to $|\sigma|$. The extensions agree on common faces, because $V$ meets each face of $\sigma$ in a dense subset of it, so they define a continuous
map on $|K|$. The bound follows from the previous step with $k=0$, by continuity.
\end{proof}

\begin{definition}[Petersen {\cite[Section~1]{Petersen1990}}]\label{def:LGC}
Let $R>0$. A \emph{contractibility function} is a function $\rho:[0,R]\to[0,\infty)$, not necessarily continuous, with $\rho(\eps)\ge\eps$ for all
$\eps$ and $\rho(\eps)\to0$ as $\eps\to0$. A metric space $X$ is \emph{LGC$(\rho)$}, locally geometrically contractible, if for all $x\in X$ and
$r\in[0,R]$ the inclusion of the ball $B(x,r)$ into $B(x,\rho(r))$ is homotopic to a constant map. It is \emph{LGC$^n(\rho)$} if for all such
$x$ and $r$ and all $k\le n$ every map of the sphere $S^k$ into $B(x,r)$ extends to a map of the disc $D^{k+1}$ into $B(x,\rho(r))$.
\end{definition}

The path in Proposition~\ref{prop:paths} is Proposition~\ref{prop:realize} for a single edge. Petersen's Main Lemma \cite[Section~2]{Petersen1990}
says, for maps given on vertices: if $X$ is LGC$^{n-1}(\rho)$, $P$ is a locally finite polytope of dimension $n$, and $f$ sends adjacent vertices
of $P$ to points at distance $<\eps$, where $\rho_{n-1}(\eps)<R$, then $f$ extends to a continuous map $P\to X$ that sends every simplex into the
ball of radius $\rho_n(\eps)$ around the image of each of its vertices. Here $\rho_1(\eps):=\eps+\rho(\eps)$ and
$\rho_k(\eps):=\eps+\rho(\rho_{k-1}(\eps))$; for $\rho(\eps)=C\eps$ this is $\rho_n(\eps)=(1+C+\dots+C^n)\eps$. For a complete space with centers,
Proposition~\ref{prop:realize} gives the same conclusion with $\rho_n(\eps)$ replaced by $\frac\lambda{1-\lambda}\eps$ for every $n$, when
$\eps\le D_0$, and without a bound on the dimension of the polytope. ($\frac\lambda{1-\lambda}$ is $1$ for $\lambda=\frac12$ and $3$ for
$\lambda=\frac34$.) In particular, let $p_0,\dots,p_m\in X$ with $\diam\{p_0,\dots,p_m\}=D<D_0$, and let $F:|\Delta|\to X$ be the map of
Proposition~\ref{prop:realize} for the simplex $\Delta$ with vertices $0,\dots,m$ and $f(i)=p_i$. The restriction of $F$ to the edges
$\{0,1\},\{1,2\},\dots,\{m,0\}$ is a loop through $p_0,\dots,p_m$. It is null-homotopic within $\frac\lambda{1-\lambda}D$ of $p_0$, because $F$ is
defined on all of $|\Delta|$.

A complete space with centers is also LGC$(\rho)$ with a linear $\rho$: by Corollary~\ref{cor:close}, applied to the inclusion of $B(x,r)$ and the
constant map to $x$, the ball $B(x,r)$ is contractible inside $B(x,\frac{4r}{1-\lambda})$ when $2r<D_0$.

The edge loops show that the Hawaiian earring has no centers for \emph{any} metric inducing its topology, for instance the Euclidean one in $\R^2$, at any $D_0$. Take a loop $C$
of diameter $D<D_0$ and points $p_0,\dots,p_m$ on $C$ in cyclic order that cut $C$ into arcs of diameter less than $\delta$. This loop is null-homotopic, and its $i$-th edge stays within $\frac\lambda{1-\lambda}\delta$ of $p_i$.
Compose with the retraction of the earring onto $C$ that sends the other loops to the wedge point. It is uniformly continuous, so for small $\delta$ each
edge goes into a short arc of $C$ containing the arc from $p_i$ to $p_{i+1}$, and the composed loop is homotopic in $C$ to $C$ itself. But it is null-homotopic,
which is impossible. The three-point argument of Remark~\ref{rem:no-centers} does not work for the Euclidean metric: for loops of radii $1/n$, the
center of the $n$-th loop lies on the $2n$-th.

\section{Path metrics and the largest shortcut}\label{sec:shortcut}

In this section $X\subset\R^N$, and $d_H$ is the Hausdorff distance in $\R^N$.

\begin{definition}[Length metric {\cite[Section~2.1]{fasy2022reconstruction}}]\label{def:length-metric}
For $x,y\in X$ let $d_X^L(x,y)$ be the infimum of the Euclidean lengths of the paths in $X$ from $x$ to $y$. We call $X$ a \emph{geodesic subspace}
of $\R^N$ if, for all $x,y\in X$, this infimum is finite and is the length of some path.
\end{definition}

\begin{remark}\label{rem:rectifiable}
A compact $X\subset\R^N$ in which any two points are joined by a path of finite length is a geodesic subspace. Indeed, take paths from $x$ to $y$ of
lengths tending to $d_X^L(x,y)$, parametrized on $[0,1]$ with constant speed. They are equicontinuous, so by the Arzel\`a--Ascoli theorem a subsequence
converges uniformly to a path in $X$, and by lower semicontinuity of length its length is at most $d_X^L(x,y)$. Finite length cannot be dropped: on the
von Koch curve $d_X^L$ is infinite.
\end{remark}

\begin{definition}[$\eps$-path metric; cf.~{\cite[Section~4]{majhi2023vietoris}}]\label{def:eps-path}
Let $(S,d)$ be a non-empty metric space and $\eps>0$. An \emph{$\eps$-path} from $a$ to $b$ in $S$ is a finite sequence $a=s_0,\dots,s_k=b$ in $S$ with
$k\ge1$ and $d(s_i,s_{i+1})<\eps$ for all $i$; its \emph{length} is $\sum_i d(s_i,s_{i+1})$. Let $d_S^\eps(a,b)$ be the infimum of the lengths of the
$\eps$-paths from $a$ to $b$ ($\infty$ if there is none). If $d_S^\eps$ is finite, we write $\Ri_\beta^\eps(S)$ for the Vietoris--Rips complex of
$(S,d_S^\eps)$ at scale $\beta$.
\end{definition}

\begin{lemma}\label{lem:eps-path}
If $d_S^\eps$ is finite, then $d\le d_S^\eps$, and $d_S^\eps(a,b)=d(a,b)$ when $d(a,b)<\eps$. Hence $d_S^\eps$ is a metric with the same topology as $d$;
in particular $(S,d_S^\eps)$ is compact if $(S,d)$ is.
\end{lemma}
\begin{proof}
The inequality is the triangle inequality for $d$. If $d(a,b)<\eps$, then $a,b$ is an $\eps$-path of length $d(a,b)$. Joining $\eps$-paths gives the triangle
inequality for $d_S^\eps$. Balls of radius $<\eps$ are the same for both metrics, so the topologies agree.
\end{proof}

\begin{proposition}[{\cite[Proposition~4.6]{majhi2023vietoris}}, {\cite[Proposition~4.7]{KMajhiTran2025}}]\label{prop:compare-path-metrics}
Let $X\subset\R^N$ be a geodesic subspace, $\xi\in(0,1)$, $\eps>0$, and let $S\subset\R^N$ satisfy $d_H(S,X)<\frac12\xi\eps$. If $x_1,x_2\in X$ and
$s_1,s_2\in S$ satisfy $\|x_i-s_i\|<\frac12\xi\eps$, then
\[
\|s_1-s_2\|\le d_S^\eps(s_1,s_2)\le\frac{d_X^L(x_1,x_2)}{1-\xi}+\xi\eps\le\frac{d_X^L(x_1,x_2)+\xi\eps}{1-\xi}.
\]
\end{proposition}
\begin{proof}
Only the middle inequality needs proof. Let $L:=d_X^L(x_1,x_2)$ and take a path in $X$ from $x_1$ to $x_2$ of length $L$. Cut it into $k\ge1$ pieces of
length at most $(1-\xi)\eps$, with $k\le\frac L{(1-\xi)\eps}+1$, and division points $x_1=p_0,\dots,p_k=x_2$. Choose $q_i\in S$ with
$\|p_i-q_i\|<\frac12\xi\eps$, with $q_0=s_1$ and $q_k=s_2$. Then $\|q_i-q_{i+1}\|$ is less than the length of the $i$-th piece plus $\xi\eps$, hence less than
$\eps$. So $q_0,\dots,q_k$ is an $\eps$-path of length at most $L+k\xi\eps\le\frac L{1-\xi}+\xi\eps$.
\end{proof}

Let $X^\eps:=\{z\in\R^N:\|z-x\|<\eps\text{ for some }x\in X\}$ be the \emph{$\eps$-thickening} of $X$, with its length metric $d_{X^\eps}^L$. On $X$,
$d_{X^\eps}^L\le d_X^L$.

\begin{definition}[Largest $(\eps,R)$-shortcut]\label{def:shortcut}
Let $X$ be a geodesic subspace of $\R^N$ and $\eps,R>0$. The \emph{largest $(\eps,R)$-shortcut} of $X$ is
\[
\nu_R^\eps(X):=\sup\big\{d_X^L(x_1,x_2)-d_{X^\eps}^L(x_1,x_2):x_1,x_2\in X,\ d_{X^\eps}^L(x_1,x_2)\le R\big\}.
\]
\end{definition}

\begin{lemma}\label{lem:shortcut}
Let $X$ be a geodesic subspace of $\R^N$.
\begin{enumerate}[(1)]
\item $\nu_R^\eps(X)\ge0$, and $\nu_R^\eps(X)$ does not decrease when $\eps$ or $R$ grows.
\item If $(X,d_X^L)$ is compact, then $\nu_R^\eps(X)\to0$ as $\eps\to0$, for every $R>0$.
\end{enumerate}
\end{lemma}
\begin{proof}
(1) Pairs with $x_1=x_2$ give $\nu_R^\eps(X)\ge0$. When $\eps$ or $R$ grows there are more pairs, and $d_{X^\eps}^L$ does not increase.

(2) Otherwise there are $c>0$, $\eps_i\to0$, $x_i,y_i\in X$ and paths $\gamma_i$ in $X^{\eps_i}$ from $x_i$ to $y_i$ of length at most
$d_X^L(x_i,y_i)-c$. Pass to a subsequence with $x_i\to x$, $y_i\to y$ in $(X,d_X^L)$. Parametrize $\gamma_i$ on $[0,1]$ with constant speed; the speeds are
at most $\diam(X,d_X^L)$, so by the Arzel\`a--Ascoli theorem a subsequence converges uniformly to a path $\gamma$ from $x$ to $y$. It lies in $X$, since $X$ is
compact in $\R^N$. Length is lower semicontinuous, so
$d_X^L(x,y)\le\operatorname{length}(\gamma)\le\liminf_i\operatorname{length}(\gamma_i)\le d_X^L(x,y)-c$, a contradiction.
\end{proof}

Part~(2) is the analogue for $\nu$ of \cite[Proposition~5.3]{KMajhiTran2025}, where $\delta_R^\eps(X)\to1$ (see Remark~\ref{rem:rest-dist}) is deduced from
the convergence for a fixed pair of points \cite[Lemma~4.10]{KMajhiTran2025} by Dini's theorem. The proof above does not use $R$:
$d_{X^\eps}^L\to d_X^L$ uniformly on $X\times X$.

\begin{proposition}[cf.~{\cite[Proposition~5.4]{KMajhiTran2025}}]\label{prop:delta_path}
Let $X$ be a geodesic subspace of $\R^N$, let $\eps,\alpha,R>0$ and $\eps':=\frac\eps2+\alpha$. Let $S\subset\R^N$ have every point at distance $<\alpha$ from
$X$, and let $x_1,x_2\in X$ and $s_1,s_2\in S$ with $\|x_i-s_i\|<\alpha$. If $d_S^\eps(s_1,s_2)+2\alpha\le R$, then
\[
d_X^L(x_1,x_2)\le d_S^\eps(s_1,s_2)+2\alpha+\nu_R^{\eps'}(X).
\]
\end{proposition}
\begin{proof}
Take an $\eps$-path in $S$ from $s_1$ to $s_2$, join consecutive points by segments, and add the segments $[x_1,s_1]$ and $[s_2,x_2]$. Points of the two added
segments are closer than $\alpha$ to $X$; every other point lies on a segment of length $<\eps$ with endpoints in $S$, so it is closer than
$\frac\eps2$ to one of them, hence closer than $\eps'$ to $X$. So this path lies in
$X^{\eps'}$, and its length is that of the $\eps$-path plus $\|x_1-s_1\|+\|x_2-s_2\|<2\alpha$. Taking the infimum over all $\eps$-paths in $S$ from $s_1$
to $s_2$, $d_{X^{\eps'}}^L(x_1,x_2)\le d_S^\eps(s_1,s_2)+2\alpha\le R$. So $(x_1,x_2)$ is one of the pairs in Definition~\ref{def:shortcut}, and
$d_X^L(x_1,x_2)\le d_{X^{\eps'}}^L(x_1,x_2)+\nu_R^{\eps'}(X)\le d_S^\eps(s_1,s_2)+2\alpha+\nu_R^{\eps'}(X)$.
\end{proof}

\begin{remark}[Large-scale distortion]\label{rem:rest-dist}
The papers \cite[Definition~5.1]{KMajhiTran2025} and \cite[Definition~2.9]{shadow} use instead the \emph{large-scale distortion}
\[
\delta_R^\eps(X):=\sup\Big\{\frac{d_X^L(x_1,x_2)}{d_{X^\eps}^L(x_1,x_2)}:x_1,x_2\in X,\ d_X^L(x_1,x_2)\ge R\Big\}.
\]
For all $R,R'>0$,
\[
\nu_R^\eps(X)\le\max\{R',(\delta_{R'}^\eps(X)-1)R\}.
\]
Indeed, if $d_{X^\eps}^L(x_1,x_2)\le R$ the difference in Definition~\ref{def:shortcut} is at
most $R'$ for $d_X^L(x_1,x_2)\le R'$, and at most $(\delta_{R'}^\eps(X)-1)\,d_{X^\eps}^L(x_1,x_2)$ otherwise. So a bound on $\delta$ gives one on $\nu$. In the
other direction, $\delta_R^\eps(X)\le R/(R-\nu)$ when $\nu:=\sup_{R'}\nu_{R'}^\eps(X)<R$, which is of use only when $\nu$ is small compared with $R$; the next
example shows that the condition on $\nu$ used in this note is much weaker than the condition on $\delta$ used in those papers.
\end{remark}

\begin{example}[A right-angle branch point]\label{ex:T-branch}
Let $G=E\cup B\subset\R^N$, where $E$ is a segment and $B$ a segment orthogonal to $E$ starting at an interior point $v$ of $E$. Let $\ell_0$ be the length
of the shortest of the three edges of $G$.

\emph{Shortcuts are short: $\nu_R^\eps(G)\le2\eps$ for all $\eps,R>0$.} If $x,y$ lie on the same segment, every path from $x$ to $y$ is at least
$\|x-y\|=d_G^L(x,y)$ long. Otherwise let $x\in B$, $y\in E$ at distances $p,q$ from $v$. A path in $G^\eps=B^\eps\cup E^\eps$ from $x$ to $y$ meets
$B^\eps\cap E^\eps$ at some $z$, and both coordinates of $z-v$ (along $B$ and along $E$) are less than $\eps$ in absolute value. So the path has length at
least $\|x-z\|+\|z-y\|\ge(p-\eps)+(q-\eps)=d_G^L(x,y)-2\eps$.

\emph{The ratio is far from $1$.} Let $p=q=\frac R2>\eps$. For $s<\eps$, the two-segment path from $x$ to $y$ turning at the point with coordinates $(s,s)$
lies in $G^\eps$, so $d_{G^\eps}^L(x,y)\le2\sqrt{(p-\eps)^2+\eps^2}\le R-2\eps+\frac{\eps^2}{p-\eps}$. Take $\xi\le\frac1{14}$,
$\beta>0$ with $\xi\beta\le\ell_0$, and $R=2\xi\beta$. The condition $\delta_{2\xi\beta}^\eps(G)\le1+\frac\xi{1+\xi}$ of \cite[Theorem~A]{KMajhiTran2025} needs
$R-d_{G^\eps}^L(x,y)\le\frac\xi{1+2\xi}R$, which forces $\eps<\beta/216$; the condition $\nu_{2\beta}^\eps(G)\le\beta/2$ of Example~\ref{ex:euclid-graphs} holds for
all $\eps\le\beta/4$.
\end{example}

\begin{remark}[Why thickenings]\label{rem:why-thickening}
Proposition~\ref{prop:delta_path} becomes false if $d_{X^{\eps'}}^L$ is replaced by the $\eps'$-path metric $d_X^{\eps'}$ in the definition of $\nu$. Let $\eps>0$
be small and let $G$ be an arc of the unit circle whose endpoints $a,b$ satisfy $\|a-b\|=1.01\,\eps$; then $d_G^L(a,b)$ is close to $2\pi$. No jump of an
$\eps$-path in $G$ crosses the gap, so $d_G^L/d_G^\eps\le\arcsin(\frac\eps2)/\frac\eps2$, and $d_G^L-d_G^\eps$ is close to $0$. Move $a$ and $b$ by
$0.019\,\eps$ towards each other, to $A$ and $B$, and put $S:=G\cup\{A,B\}$. Then $\|A-B\|=0.972\,\eps$, so $d_S^\eps(A,B)=0.972\,\eps$, with $\alpha$
slightly above $0.019\,\eps$. With thickenings there is no contradiction: $\eps'>0.519\,\eps$, so $G^{\eps'}\supset[a,b]$ and $\nu_R^{\eps'}(G)$ is large. In the
same way \cite[Proposition~5.4]{KMajhiTran2025} becomes false if $d_{X^\eps}^L$ is replaced by $d_X^\eps$ there.
\end{remark}

\section{Maps from the barycentric subdivision}\label{sec:sd}

We write $\operatorname{sd}K$ for the barycentric subdivision of a simplicial complex $K$: its vertices are the simplices of $K$, and its simplices
are the chains $\sigma_0\subsetneq\dots\subsetneq\sigma_k$. We identify $|\operatorname{sd}K|$ with $|K|$.

\begin{lemma}[extending {\cite[Proposition~2.3]{majhi2023vietoris}}, {\cite[Lemma~2.10]{KMajhiTran2025}}]\label{lem:barycenter-map}
Let $L$ be a flag complex, and let $f:K\to L$ and $g:\operatorname{sd}K\to L$ be simplicial maps. Suppose that, for every simplex $\sigma$ of $K$,
the vertices of $f(\sigma)$ together with the vertex $g(\sigma)$ span a simplex of $L$. Then $|f|$ and $|g|$ are homotopic.
\end{lemma}
\begin{proof}
Triangulate $|K|\times[0,1]$ with $K$ at the bottom and $\operatorname{sd}K$ at the top: the simplices are the non-empty sets
$\tau\cup\{\sigma_0\subsetneq\dots\subsetneq\sigma_k\}$, where $\tau$ is empty or a simplex of $K$ at the bottom, the chain is empty or a
simplex of $\operatorname{sd}K$ at the top, and $\tau\subset\sigma_0$. Use $f$ on the bottom vertices and $g$ on the top vertices. In such a
simplex, two bottom vertices, or two top vertices, go to the ends of an edge of $L$ or to one vertex. The same holds for a bottom vertex
$v\in\tau$ and a top vertex $\sigma_j$, because $v\in\tau\subset\sigma_j$. Since $L$ is a flag complex, we get a simplicial map on
$|K|\times[0,1]$, and hence a homotopy from $|f|$ to $|g|$.
\end{proof}

\begin{remark}\label{rem:extra-assumptions}
Lemma~\ref{lem:barycenter-map} extends \cite[Proposition~2.3]{majhi2023vietoris}, which is restated as \cite[Lemma~2.10]{KMajhiTran2025} and
\cite[Lemma~A.2]{shadow}, in two ways. First, $K$ is pure of finite dimension there and arbitrary here. We need this in
Proposition~\ref{prop:inclusions}, where $K=\Ri_t(X)$ need not have finite dimension. Second, the cited versions assume that $g(v)=f(v)$ for every
vertex $v$ of $K$, and Lemma~\ref{lem:barycenter-map} does not. In the applications below, and in the cited papers, $f=\mathrm{id}$ and
$g(\{s\})=\Phi(\Psi(s))$ for maps $\Phi$, $\Psi$ induced by a correspondence, and $\Phi(\Psi(s))=s$ need not hold. The proof is also different: one
simplicial map on a triangulation of $|K|\times[0,1]$, in place of straight-line homotopies over a partition of $[0,1]$.
\end{remark}

\section{Inclusions of Vietoris--Rips complexes}

\begin{proposition}\label{prop:inclusions}
Let $X$ have $\lambda$-centers below $D_0$. If $0<\beta\le\beta'<D_0$, then the inclusion $\Ri_\beta(X)\to\Ri_{\beta'}(X)$ is a homotopy
equivalence.
\end{proposition}
\begin{proof}
First let $\beta<t\le\beta/\lambda$ with $t<D_0$, and put $K:=\Ri_t(X)$. Let $\iota:\Ri_\beta(X)\to K$ be the inclusion. To each simplex
$\sigma$ of $K$ assign the point $F(\sigma):=c(\sigma)$ of $X$.

$F$ is a simplicial map $\operatorname{sd}K\to\Ri_\beta(X)$: any two members of a chain are nested, say $\sigma'\subset\sigma$, and then
$d(c(\sigma'),c(\sigma))\le\lambda\diam(\sigma)\le\lambda t\le\beta$ by Definition~\ref{def:centers}~(2).

By Remark~\ref{rem:lambda-half}, $\sigma\cup\{c(\sigma)\}$ has the same diameter as $\sigma$. So Lemma~\ref{lem:barycenter-map} applies to
$\mathrm{id}_K$ and $\iota\circ F$, and to $\mathrm{id}_{\Ri_\beta(X)}$ and the restriction of $F$ to $\operatorname{sd}\Ri_\beta(X)$. Hence
$|\iota|\circ|F|$ and $|F|\circ|\iota|$ are homotopic to the identity, and $\iota$ is a homotopy equivalence.

In general, choose $\beta=t_0<t_1<\dots<t_m=\beta'$ with $t_{i}\le t_{i-1}/\lambda$; finitely many steps suffice since $\lambda<1$. The
inclusion $\Ri_\beta(X)\to\Ri_{\beta'}(X)$ is the composition of the inclusions $\Ri_{t_{i-1}}(X)\to\Ri_{t_i}(X)$.
\end{proof}

The homotopy $\rho\circ\varphi\simeq\mathrm{id}_X$ in Theorem~\ref{thm:hausmann} comes from two general facts about maps into a space with centers,
arranged as in Ferry's notes \cite[Chapter~29]{FerryNotes}: a function that is continuous up to a fixed error can be replaced by a continuous map
(Lemma~\ref{lem:approx}), and so close maps are homotopic (Corollary~\ref{cor:close}).

\begin{definition}[{\cite[Definition~29.2]{FerryNotes}}]\label{def:eps-delta}
Let $Z$ and $X$ be metric spaces and $\eps,\delta>0$. A function $h:Z\to X$ is \emph{$(\eps,\delta)$-continuous} if
\[
d(z,z')<\delta\ \Longrightarrow\ d(h(z),h(z'))<\eps .
\]
Such a function need not be continuous.
\end{definition}

\begin{lemma}[Approximation relative to a closed set]\label{lem:approx}
Let $X$ be complete with $\lambda$-centers below $D_0$. Let $Z$ be a metric space, $A\subset Z$ a closed subset (possibly empty), and $h:Z\to X$ a
function that is $(\eps,\delta)$-continuous for some $0<\eps\le D_0$ and $\delta>0$, and whose restriction to $A$ is continuous. Then there is a
continuous map $\bar h:Z\to X$ with
\[
\bar h=h\ \text{ on }A\qquad\text{and}\qquad d(\bar h(z),h(z))<\frac{\eps}{1-\lambda}\ \text{ for all }z\in Z.
\]
\end{lemma}
\begin{proof}
We write $d(z,A)$ for the distance from $z$ to $A$, with $d(z,\emptyset)=\infty$.

\emph{The cover.} For $z\in Z\setminus A$ put $r(z):=\min\{\frac14d(z,A),\frac\delta8\}$. The balls $B(z,r(z))$ cover the open set $Z\setminus A$ and
do not meet $A$. Since $Z\setminus A$ is a metric space, it is paracompact, so there is a locally finite partition of unity $\{\chi_j\}_{j\in J}$ on
$Z\setminus A$ such that each set $U_j:=\{\chi_j>0\}$ is non-empty and lies in one of these balls. Choose $z_j$ with $U_j\subset B(z_j,r(z_j))$.

\emph{The base points.} If $d(z_j,A)<\frac\delta8$, choose $p_j\in A$ with $d(z_j,p_j)<2\,d(z_j,A)$. Otherwise put $p_j:=z_j$. Let $z\in U_j$. Then
$d(z,z_j)<r(z_j)\le\frac14d(z_j,A)$, so $d(z_j,A)\le d(z,A)+\frac14d(z_j,A)$, that is,
\begin{equation}\label{eq:zj}
d(z_j,A)\le\tfrac43\,d(z,A).
\end{equation}
If $p_j\in A$, then $d(z,p_j)<\frac14d(z_j,A)+2\,d(z_j,A)=\frac94d(z_j,A)$, which is at most $3\,d(z,A)$ by \eqref{eq:zj} and less than
$\frac{9}{32}\delta$. If $p_j=z_j$, then $d(z,p_j)<\frac\delta8$. So
\begin{equation}\label{eq:pj}
d(z,p_j)<\tfrac\delta2\ \text{ for }z\in U_j,\qquad\text{and}\qquad d(z,p_j)\le3\,d(z,A)\ \text{ if moreover }p_j\in A.
\end{equation}

\emph{The map.} Let $N$ be the nerve of $\{U_j\}$: its simplices are the finite non-empty sets $\sigma\subset J$ with $\bigcap_{j\in\sigma}U_j\ne\emptyset$.
Put $f(j):=h(p_j)$. If $z\in\bigcap_{j\in\sigma}U_j$, then $d(p_j,p_k)<\delta$ for $j,k\in\sigma$ by \eqref{eq:pj}, so $d(f(j),f(k))<\eps$. Hence
$\diam f(\sigma)<\eps\le D_0$, and Proposition~\ref{prop:realize} gives a continuous $E:|N|\to X$. For $z\in Z\setminus A$ let
$\sigma(z):=\{j:\chi_j(z)>0\}$, a simplex of $N$, and let $\chi(z):=\sum_j\chi_j(z)\,j\in|\sigma(z)|$. Each point of $Z\setminus A$ has a neighbourhood
on which only finitely many $\chi_j$ are non-zero; there $\chi$ is a continuous map into a finite subcomplex. So $\chi:Z\setminus A\to|N|$ is continuous.
Define
\[
\bar h:=E\circ\chi\ \text{ on }Z\setminus A,\qquad \bar h:=h\ \text{ on }A.
\]

\emph{Closeness.} Let $z\in Z\setminus A$ and $j\in\sigma(z)$. Proposition~\ref{prop:realize} gives
$d(\bar h(z),f(j))\le\frac\lambda{1-\lambda}\diam f(\sigma(z))<\frac\lambda{1-\lambda}\eps$, and $d(f(j),h(z))=d(h(p_j),h(z))<\eps$ by \eqref{eq:pj}.
So $d(\bar h(z),h(z))<\big(\frac\lambda{1-\lambda}+1\big)\eps=\frac\eps{1-\lambda}$.

\emph{Continuity.} $\bar h$ is continuous on the open set $Z\setminus A$. Let $a\in A$ and $\eps'>0$. Since $h|_A$ is continuous, there is $\theta>0$ with
$d(h(a'),h(a))<\eps'$ for all $a'\in A$ with $d(a',a)<\theta$. Let $z\in Z\setminus A$ with $d(z,a)<\min\{\frac\theta4,\frac{3}{32}\delta\}$, and let
$j\in\sigma(z)$. By \eqref{eq:zj}, $d(z_j,A)\le\frac43d(z,a)<\frac\delta8$, so $p_j\in A$, and by \eqref{eq:pj}
$d(p_j,a)\le3\,d(z,A)+d(z,a)\le4\,d(z,a)<\theta$. Hence $d(f(j),h(a))<\eps'$ for every $j\in\sigma(z)$, so $\diam f(\sigma(z))<2\eps'$ and
\[
d(\bar h(z),h(a))\le d(\bar h(z),f(j))+d(f(j),h(a))<\Big(\frac{2\lambda}{1-\lambda}+1\Big)\eps'.
\]
For $z\in A$ with $d(z,a)<\theta$ we have $d(\bar h(z),h(a))<\eps'$. So $\bar h$ is continuous at $a$.
\end{proof}

\begin{corollary}[Close maps are homotopic]\label{cor:close}
Let $X$ be complete with $\lambda$-centers below $D_0$. Let $Y$ be a metrizable space and $f_1,f_2:Y\to X$ continuous maps with
$d(f_1(y),f_2(y))\le\eta$ for all $y\in Y$, where $2\eta<D_0$. Then $f_1\simeq f_2$. More precisely, for every $\eps$ with $2\eta<\eps\le D_0$ there
is a homotopy $H$ from $f_1$ to $f_2$ with
\[
d(H(y,t),f_1(y))<\frac{\eps}{1-\lambda}+\eta\qquad\text{for all }(y,t)\in Y\times[0,1].
\]
\end{corollary}
\begin{proof}
Let $d_Y$ be a metric on $Y$. Then $d'(y,y'):=d_Y(y,y')+d(f_1(y),f_1(y'))$ is a metric on $Y$ with the same topology, because $f_1$ is continuous, and
$d(f_1(y),f_1(y'))\le d'(y,y')$. On $Z:=Y\times[0,1]$ take the metric $d_Z((y,s),(y',t)):=d'(y,y')+|s-t|$, which gives the product topology. Let
$A:=Y\times\{0,1\}$ and
\[
h(y,t):=\begin{cases}f_1(y),&t<\frac12,\\ f_2(y),&t\ge\frac12.\end{cases}
\]
On $A$, $h$ is $f_1$ on $Y\times\{0\}$ and $f_2$ on $Y\times\{1\}$, so $h|_A$ is continuous. For all $(y,s),(y',t)$, the point $h(y,s)$ is within $\eta$
of $f_1(y)$ and $h(y',t)$ is within $\eta$ of $f_1(y')$, so
\[
d(h(y,s),h(y',t))\le d(f_1(y),f_1(y'))+2\eta\le d_Z((y,s),(y',t))+2\eta .
\]
Thus $h$ is $(\eps,\delta)$-continuous with $\delta:=\eps-2\eta>0$. Lemma~\ref{lem:approx} gives a continuous $H:=\bar h$ on $Y\times[0,1]$ with
$H(y,0)=f_1(y)$, $H(y,1)=f_2(y)$ and $d(H(y,t),h(y,t))<\frac\eps{1-\lambda}$; and $d(h(y,t),f_1(y))\le\eta$.
\end{proof}

\begin{theorem}[Hausmann's theorem from centers]\label{thm:hausmann}
Let $X$ be a complete metric space with $\lambda$-centers below $D_0$. Then $\Ri_\beta(X)\simeq X$ for every $0<\beta<D_0$.
\end{theorem}
\begin{proof}
Geometric realizations carry the weak topology. By Proposition~\ref{prop:inclusions} it suffices to treat one $\beta$. Choose $\beta,r>0$ with $2r\le\beta$,
$\beta':=\max\{\beta,\frac{\lambda}{1-\lambda}\beta+r\}<D_0$ and $2\eta<D_0$, where $\eta:=r+\frac{2\lambda r}{1-\lambda}$.

\emph{The maps.} Proposition~\ref{prop:realize}, with $K=\Ri_\beta(X)$ and $f$ the identity on vertices, gives a continuous $\rho:|\Ri_\beta(X)|\to X$ with
$d(\rho(p),v)\le\frac\lambda{1-\lambda}\beta$ for $p\in|\sigma|$ and $v\in\sigma$. Since $X$ is paracompact, there is a locally finite partition of unity
$\{\psi_i\}$ with $\operatorname{supp}\psi_i\subset B(x_i,r)$, $x_i\in X$. Put $\varphi(x):=\sum_i\psi_i(x)\,x_i$. The $x_i$ with $\psi_i(x)>0$ are within $r$ of
$x$, so they span a simplex of $\Ri_{2r}(X)\subset\Ri_\beta(X)$. Near each point only finitely many $\psi_i$ are non-zero, so $\varphi$ is locally a continuous
map into a finite subcomplex; hence $\varphi:X\to|\Ri_\beta(X)|$ is continuous.

\emph{$\varphi\circ\rho\simeq\mathrm{id}$.} Let $p\in|\sigma|$, and let $\tau$ be the simplex spanned by the $x_i$ with $\psi_i(\rho(p))>0$. Each vertex of $\tau$ is within
$r$ of $\rho(p)$, hence within $\frac\lambda{1-\lambda}\beta+r$ of each vertex of $\sigma$; with $\diam\sigma\le\beta$ and $\diam\tau\le2r$, $\sigma\cup\tau$ is a simplex of
$\Ri_{\beta'}(X)$. So $H(p,t):=(1-t)\,p+t\,\varphi\rho(p)$ is defined in $|\Ri_{\beta'}(X)|$. The compact set $\rho(|\sigma|)$ meets the supports of only finitely
many $\psi_i$, so on $|\sigma|\times[0,1]$ the map $H$ is continuous into a finite subcomplex. Since $|\Ri_\beta(X)|\times[0,1]$ has the weak topology with
respect to the sets $|\sigma|\times[0,1]$, $H$ is continuous. Thus $\iota\circ\varphi\circ\rho\simeq\iota$ for the inclusion
$\iota:|\Ri_\beta(X)|\to|\Ri_{\beta'}(X)|$, which is a homotopy equivalence by Proposition~\ref{prop:inclusions}; so $\varphi\circ\rho\simeq\mathrm{id}$.

\emph{$\rho\circ\varphi\simeq\mathrm{id}_X$.} Since $\varphi(x)$ lies in a simplex with vertices within $r$ of $x$ and of diameter $\le2r$,
Proposition~\ref{prop:realize} gives $d(\rho\varphi(x),x)\le r+\frac{2\lambda r}{1-\lambda}=\eta$ for all $x\in X$. Since $2\eta<D_0$,
Corollary~\ref{cor:close} with $Y=X$, $f_1=\mathrm{id}_X$ and $f_2=\rho\circ\varphi$ gives $\rho\circ\varphi\simeq\mathrm{id}_X$.

Hence $\rho$ and $\varphi$ are inverse homotopy equivalences.
\end{proof}

\begin{remark}\label{rem:hausmann}
No compactness is used, and the centers need not depend continuously on anything. So the hypothesis $\Ri_{t_0}(X)\simeq X$ in the results below holds
for every complete $X$ with $\lambda$-centers below $D_0$. We keep it as a hypothesis only so that the results also cover incomplete spaces that satisfy it.
\end{remark}

\begin{remark}\label{rem:ferry}
Lemma~\ref{lem:approx} and Corollary~\ref{cor:close} are the statements of \cite[Theorem~29.7 and Corollary~29.9]{FerryNotes} with centers in place of
the hypothesis that $X$ is a compact ANR. There the domain is compact, and the relative case uses a triangulation that becomes finer near the closed
set. Here the domain is any metric space, and the cover by the balls $B(z,r(z))$ does the same job; it is the cover in Dugundji's proof of his
extension theorem \cite{Dugundji1951}. Proposition~\ref{prop:realize} takes the place of the induction over skeleta in
\cite[Proposition~29.30]{FerryNotes}, with a loss that does not grow with the dimension (see the text after Definition~\ref{def:LGC}). The proof of
Theorem~\ref{thm:hausmann} has the form of the easy half of Hanner's theorem \cite[Theorem~29.35]{FerryNotes}: a map to a complex from a partition
of unity, a map back, and composites close to the identity.
\end{remark}

\begin{remark}[Neighbourhood extensions]\label{rem:ANR}
This remark is not used below. The construction in Lemma~\ref{lem:approx}, with all base points in $A$, also extends a continuous map $F:A\to X$ from a
closed subset $A$ of a metric space $Z$ to a neighbourhood of $A$. Take $r(z):=\frac14d(z,A)$, $p_j\in A$ with $d(z_j,p_j)<2\,d(z_j,A)$, and
$f(j):=F(p_j)$. For $a\in A$ choose $\theta(a)>0$ with $d(F(a'),F(a))<\frac13D_0$ for $a'\in A$ with $d(a',a)<\theta(a)$, and let
$V:=\bigcup_{a\in A}B(a,\frac14\theta(a))$. If $z\in V\setminus A$ and $d(z,a)<\frac14\theta(a)$, then every $p_j$ with $\chi_j(z)>0$ is within
$4\,d(z,a)<\theta(a)$ of $a$, so $\diam f(\sigma(z))<\frac23D_0$. The simplices $\sigma$ of $N$ with $\diam f(\sigma)<D_0$ form a subcomplex $N'$, and
$\chi$ maps $V\setminus A$ into $|N'|$. With $E':|N'|\to X$ from Proposition~\ref{prop:realize}, the map equal to $E'\circ\chi$ on $V\setminus A$ and to
$F$ on $A$ is continuous, by the argument for continuity in Lemma~\ref{lem:approx}. In particular, a complete space with $\lambda$-centers below some
$D_0$ is a neighbourhood retract of every metrizable space that contains it as a closed subset, that is, an ANR.
\end{remark}

\section{Reconstruction up to homotopy}\label{sec:recon}

A \emph{correspondence} between sets $X$ and $S$ is a set $\C\subset X\times S$ whose projections to $X$ and to $S$ are onto. Maps
$\Phi:X\to S$ and $\Psi:S\to X$ are \emph{induced by $\C$} if $(x,\Phi(x))\in\C$ for all $x\in X$ and $(\Psi(s),s)\in\C$ for all $s\in S$.

\begin{theorem}\label{thm:main}
Let $X$ be a metric space with $\lambda$-centers below $D_0$, such that $\Ri_{t_0}(X)\simeq X$ for some $0<t_0<D_0$ (by Theorem~\ref{thm:hausmann}, this holds if $X$ is complete). Let $S$ be a metric space,
$\C\subset X\times S$ a correspondence, and $a,b,\beta>0$ with $\lambda b\le a$ and $b<D_0$. Suppose that for all $(x,s),(x',s')\in\C$
\begin{enumerate}[(1)]
\item if $d_X(x,x')\le a$, then $d_S(s,s')\le\beta$, and
\item if $d_S(s,s')\le\beta$, then $d_X(x,x')\le b$.
\end{enumerate}
Then $\Ri_\beta(S)\simeq X$.
\end{theorem}
\begin{proof}
We may assume that $a\le b$; otherwise replace $a$ by $b$. Then $a<D_0$, so $\Ri_a(X)\simeq\Ri_{t_0}(X)\simeq X$ by
Proposition~\ref{prop:inclusions}. Let $\Phi$ and $\Psi$ be maps induced by $\C$. By (1) and (2) they give simplicial maps
\[
\Ri_a(X)\xrightarrow{\ \Phi\ }\Ri_\beta(S)\xrightarrow{\ \Psi\ }\Ri_b(X).
\]

\emph{Left inverse.} Let $x,x'$ be vertices of a simplex of $\Ri_a(X)$, so $d_X(x,x')\le a$. Put $s:=\Phi(x)$ and $s':=\Phi(x')$. Then
$d_S(s,s')\le\beta$ by (1). Since $(x,s)\in\C$ and $(\Psi(s'),s')\in\C$, condition (2) gives $d_X(x,\Psi(s'))\le b$. Hence $\Psi\circ\Phi$ is
contiguous to the inclusion $\Ri_a(X)\to\Ri_b(X)$, which is a homotopy equivalence by Proposition~\ref{prop:inclusions}. So $|\Phi|$ has a left
homotopy inverse.

\emph{Right inverse.} To each simplex $\sigma=\{s_0,\dots,s_k\}$ of $\Ri_\beta(S)$, that is, to each vertex of $\operatorname{sd}\Ri_\beta(S)$,
assign a point $F(\sigma)$ of $X$ as follows. By (2), the finite set $\Psi(\sigma)=\{\Psi(s_0),\dots,\Psi(s_k)\}$ has diameter at most $b<D_0$. Put
$F(\sigma):=c(\Psi(\sigma))$. Then:
\begin{enumerate}[(i)]
\item \emph{$F:\operatorname{sd}\Ri_\beta(S)\to\Ri_a(X)$ is simplicial.} Any two members of a chain are nested, say $\sigma'\subset\sigma$. Then
$\Psi(\sigma')\subset\Psi(\sigma)$, so $d_X(F(\sigma'),F(\sigma))\le\lambda b\le a$ by Definition~\ref{def:centers}~(2).
\item \emph{$\sigma$ together with the point $\Phi(F(\sigma))$ is a simplex of $\Ri_\beta(S)$.} Put $p:=F(\sigma)$. For every vertex $s_i$ of $\sigma$,
$d_X(p,\Psi(s_i))\le\lambda b\le a$ by Definition~\ref{def:centers}~(1). Since $(p,\Phi(p))\in\C$ and $(\Psi(s_i),s_i)\in\C$, condition (1) gives
$d_S(\Phi(p),s_i)\le\beta$.
\end{enumerate}
By (i), $\Phi\circ F:\operatorname{sd}\Ri_\beta(S)\to\Ri_\beta(S)$ is simplicial. By (ii), Lemma~\ref{lem:barycenter-map} applies with $K=L=\Ri_\beta(S)$,
$f=\mathrm{id}$ and $g=\Phi\circ F$. So $|\Phi|\circ|F|$ is homotopic to the identity: $|F|$ is a right homotopy inverse of $|\Phi|$.

Since $|\Phi|$ has a left and a right homotopy inverse, it is a homotopy equivalence. Hence $\Ri_\beta(S)\simeq\Ri_a(X)\simeq X$.
\end{proof}

\begin{remark}\label{rem:no-whitehead}
The proof gives both homotopy inverses explicitly. It does not use Whitehead's theorem, so no finiteness of $S$ or of the homotopy type of $X$ is
needed (compare \cite[Remark~3.5]{KMajhiTran2025}). The triangle inequality in $S$ is not used either.
\end{remark}

\begin{definition}\label{def:close}
Let $\eta\ge0$ and $R>0$. Metric spaces $X$ and $S$ are \emph{$(\eta,R)$-close} if there is a correspondence $\C\subset X\times S$ such that for all
$(x,s),(x',s')\in\C$
\[
\min\{d_X(x,x'),d_S(s,s')\}\le R\quad\Longrightarrow\quad|d_X(x,x')-d_S(s,s')|\le2\eta.
\]
If $X$ and $S$ are compact and $d_{GH}(X,S)<\eta$, they are $(\eta,R)$-close for every $R$: a correspondence of distortion $<2\eta$ exists.
\end{definition}

\begin{corollary}\label{cor:GH}
Let $X$ be as in Theorem~\ref{thm:main}, and let $S$ be $(\eta,R)$-close to $X$. If $\beta\le R$, $\beta+2\eta<D_0$ and
\[
2(1+\lambda)\,\eta\le(1-\lambda)\,\beta,
\]
then $\Ri_\beta(S)\simeq X$.
\end{corollary}
\begin{proof}
Apply Theorem~\ref{thm:main} with $a:=\beta-2\eta$ and $b:=\beta+2\eta$. If $d_X(x,x')\le a\le R$, then $d_S(s,s')\le a+2\eta=\beta$; this is (1).
If $d_S(s,s')\le\beta\le R$, then $d_X(x,x')\le\beta+2\eta=b$; this is (2). Finally, $\lambda b\le a$ means $\lambda(\beta+2\eta)\le\beta-2\eta$, which is
the displayed condition. It also gives $a>0$ when $\eta>0$.
\end{proof}

\begin{corollary}[Stability]\label{cor:stability}
Let $X$ and $X'$ both satisfy the hypotheses of Theorem~\ref{thm:main}, with the same $\lambda$ and $D_0$. If $X$ and $X'$ are $(\eta,R)$-close, with $\eta>0$,
\[
\eta<\frac{1-\lambda}4\,D_0\qquad\text{and}\qquad R\ge\frac{2(1+\lambda)}{1-\lambda}\,\eta,
\]
then $X\simeq X'$. In particular, compact $X$ and $X'$ with $d_{GH}(X,X')<\frac{1-\lambda}4D_0$ are homotopy equivalent.
\end{corollary}
\begin{proof}
Put $\beta:=\frac{2(1+\lambda)}{1-\lambda}\eta$. Then $\beta\le R$, and $\beta+2\eta=\frac{4\eta}{1-\lambda}<D_0$. By Corollary~\ref{cor:GH} with
$S=X'$, $\Ri_\beta(X')\simeq X$. Since $\beta<D_0$, Proposition~\ref{prop:inclusions} and the hypothesis on $X'$ give $\Ri_\beta(X')\simeq X'$.
\end{proof}

\section{Euclidean reconstruction}\label{sec:euclid}

In this section $X\subset\R^N$ is a compact geodesic subspace, regarded as the metric space $(X,d_X^L)$. In particular ``$X$ has $\lambda$-centers'' and
``$\Ri_{t_0}(X)\simeq X$'' refer to $d_X^L$.

\begin{theorem}\label{thm:euclid}
Let $X$ have $\lambda$-centers below $D_0$, with $\Ri_{t_0}(X)\simeq X$ for some $0<t_0<D_0$ (this holds if $(X,d_X^L)$ is complete). Let $\xi\in(0,1)$ and $\eps,\beta>0$, and let $S\subset\R^N$ be
compact with $d_H(S,X)<\frac12\xi\eps$. Put
\[
\eps':=\frac{1+\xi}2\,\eps,\qquad \nu:=\nu^{\eps'}_{\beta+\xi\eps}(X),\qquad a:=(1-\xi)(\beta-\xi\eps),\qquad b:=\beta+\xi\eps+\nu.
\]
If $\lambda b\le a$ and $b<D_0$, then $\Ri_\beta^\eps(S)\simeq X$. More precisely, Theorem~\ref{thm:main} applies to $(X,d_X^L)$, $(S,d_S^\eps)$ and the
correspondence
\[
\C:=\big\{(x,s)\in X\times S:\ \|x-s\|<\tfrac12\xi\eps\big\}.
\]
\end{theorem}
\begin{proof}
Since $X$ and $S$ are compact and $d_H(S,X)<\frac12\xi\eps$, every point of either set is at distance $<\frac12\xi\eps$ from a point of the other; so $\C$ is a
correspondence. By Proposition~\ref{prop:compare-path-metrics}, $d_S^\eps$ is finite. Let $(x,s),(x',s')\in\C$.

(1) If $d_X^L(x,x')\le a$, then by Proposition~\ref{prop:compare-path-metrics}
$d_S^\eps(s,s')\le\frac{a}{1-\xi}+\xi\eps=\beta$.

(2) If $d_S^\eps(s,s')\le\beta$, apply Proposition~\ref{prop:delta_path} with $\alpha:=\frac12\xi\eps$ and $R:=\beta+\xi\eps$; then $\frac\eps2+\alpha=\eps'$ and
$d_S^\eps(s,s')+2\alpha\le R$. So $d_X^L(x,x')\le\beta+\xi\eps+\nu=b$.

Since $\lambda b\le a$ and $b<D_0$, Theorem~\ref{thm:main} gives $\Ri^\eps_\beta(S)\simeq X$.
\end{proof}

The correspondence is the nearest-point one: a point of $S$ is matched with the points of $X$ near it in $\R^N$. Applications that compare the reconstruction
with $X$ point by point need exactly this.

\begin{corollary}\label{cor:euclid-simple}
In the setting of Theorem~\ref{thm:euclid}, suppose $\eps\le\beta$, and put $\nu:=\nu^\eps_{2\beta}(X)$. Then $\Ri^\eps_\beta(S)\simeq X$ in each of the cases
\begin{enumerate}[(i)]
\item $\lambda=\frac12$, $\xi\le\frac1{10}$, $\nu\le\frac\beta2$ and $\beta<\frac58D_0$;
\item $\lambda=\frac34$, $\xi\le\frac1{20}$, $\nu\le\frac\beta7$ and $\beta\le\frac56D_0$.
\end{enumerate}
\end{corollary}
\begin{proof}
Since $\xi<1$ and $\xi\eps\le\beta$, we have $\eps'\le\eps$ and $\beta+\xi\eps\le2\beta$, so the $\nu$ of Theorem~\ref{thm:euclid} is at most $\nu^\eps_{2\beta}(X)$
by Lemma~\ref{lem:shortcut}. (i) $a\ge\frac9{10}\cdot\frac9{10}\beta=0.81\,\beta$ and $b\le1.1\,\beta+\nu\le1.6\,\beta$, so $\lambda b\le0.8\,\beta\le a$ and
$b<D_0$. (ii) $a\ge(\frac{19}{20})^2\beta>0.902\,\beta$ and $b\le(1.05+\frac17)\beta<1.193\,\beta$, so $\lambda b<0.895\,\beta<a$ and $b<0.995\,D_0$.
\end{proof}

\begin{corollary}[Euclidean stability]\label{cor:euclid-stability}
Let $X,X'\subset\R^N$ both satisfy the hypotheses of Theorem~\ref{thm:euclid} on $X$, with the same $\lambda$ and $D_0$. Let $\xi\in(0,1)$, $\eps,\beta>0$,
$d_H(X,X')<\frac12\xi\eps$, and
\[
\nu:=\max\big\{\nu^{\eps'}_{\beta+\xi\eps}(X),\,\nu^{\eps'}_{\beta+\xi\eps}(X')\big\},\qquad \eps'=\tfrac{1+\xi}2\eps .
\]
If $\lambda(\beta+\xi\eps+\nu)\le(1-\xi)(\beta-\xi\eps)$ and $\beta+\xi\eps+\nu<D_0$, then $X\simeq\Ri^\eps_\beta(X')\simeq X'$. In particular, with
$\nu^\beta_{2\beta}$ in place of $\nu$:
\begin{enumerate}[(i)]
\item if $\lambda=\frac12$, then $X\simeq X'$ whenever $d_H(X,X')<\frac\beta{20}$ for some $\beta<\frac58D_0$ with $\nu^\beta_{2\beta}(X),\nu^\beta_{2\beta}(X')\le\frac\beta2$;
\item if $\lambda=\frac34$, then $X\simeq X'$ whenever $d_H(X,X')<\frac\beta{40}$ for some $\beta\le\frac56D_0$ with $\nu^\beta_{2\beta}(X),\nu^\beta_{2\beta}(X')\le\frac\beta7$.
\end{enumerate}
\end{corollary}
\begin{proof}
Theorem~\ref{thm:euclid} with $S=X'$ gives $\Ri^\eps_\beta(X')\simeq X$. Theorem~\ref{thm:euclid} for $X'$ with $S=X'$ (so $d_H(S,X')=0$) gives
$\Ri^\eps_\beta(X')\simeq X'$; both use only the displayed conditions, since $\nu$ bounds the shortcut of each space. For (i) and (ii) apply
Corollary~\ref{cor:euclid-simple} twice in the same way, with $\eps=\beta$ and $\xi=\frac1{10}$, respectively $\xi=\frac1{20}$.
\end{proof}

\section{Examples and consequences}\label{sec:examples}

\begin{example}[Metric graphs]\label{ex:graphs-app}
For $G$ as in Example~\ref{ex:graphs}, $G$ is compact, so by Theorem~\ref{thm:hausmann} the hypotheses of
Theorem~\ref{thm:main} hold with $\lambda=\frac12$ and $D_0=\ell(G)/3$. Corollary~\ref{cor:GH} needs $\eta\le\beta/6$ and $\beta+2\eta<\ell(G)/3$, and
Corollary~\ref{cor:stability} gives $G\simeq G'$ if $d_{GH}(G,G')<\ell_0/24$ when both shortest cycles have length $\ge\ell_0$.
\end{example}

\begin{remark}\label{rem:majhi}
In \cite{majhi2023vietoris}, $d_{GH}$ is half the infimum of distortions (Definition~2.2 there), and Section~3.2 passes from $d_{GH}(G,S)<\frac\beta3$ to a
correspondence of distortion $<\frac\beta3$. With that normalization, the conclusion of \cite[Theorem~3.7]{majhi2023vietoris} is established when
$d_{GH}(G,S)<\frac\beta6$; under this hypothesis the argument gives stability of graphs below $\ell_0/32$, compared with $\ell_0/24$ from
Corollary~\ref{cor:stability}.
\end{remark}

\begin{example}[Spaces with curvature $\le\kappa$]\label{ex:KMT-app}
For $X$ as in Example~\ref{ex:KMT}, $X$ is compact, so Theorem~\ref{thm:hausmann} gives $\Ri_t(X)\simeq X$ for $0<t<\Delta(X)$, without the
Hausmann theorem \cite[Theorem~3.2]{KMajhiTran2025} used there. Corollary~\ref{cor:GH} with $\eta=\xi\beta$ and $R=\beta$ needs $\xi\le\frac1{14}$ and $(1+2\xi)\beta<\Delta(X)$: this is
\cite[Theorem~B]{KMajhiTran2025}, for the closed complexes. Corollary~\ref{cor:stability} gives the threshold $\Delta/16$ of \cite[Theorem~C]{KMajhiTran2025}
at $\xi=\frac1{14}$.
\end{example}

\begin{example}[CAT(0) spaces]\label{ex:CAT0-app}
For $X$ as in Example~\ref{ex:CAT0}, Theorem~\ref{thm:hausmann} gives $\Ri_\beta(X)\simeq X$ for every $\beta>0$, and Corollary~\ref{cor:GH} needs only $\eta\le\frac{\sqrt2-1}{2(\sqrt2+1)}\beta\approx0.086\,\beta$.
\end{example}

\begin{example}[Snowflakes]\label{ex:snowflake-app}
Let $X$ satisfy the hypotheses of Theorem~\ref{thm:main}, and let $0<\alpha<1$. Since $\Ri_t(X,d^\alpha)=\Ri_{t^{1/\alpha}}(X,d)$ as simplicial complexes,
$(X,d^\alpha)$ satisfies them too, with $\lambda^\alpha$, $D_0^\alpha$ and $t_0^\alpha$ (Example~\ref{ex:snowflake}). For a metric graph $G$
(Example~\ref{ex:graphs-app}), Corollary~\ref{cor:GH} gives $\Ri_\beta(S)\simeq G$ for every $S$ that is $(\eta,R)$-close to $(G,d^\alpha)$, provided
$\beta\le R$, $\beta+2\eta<(\ell(G)/3)^\alpha$ and $2(1+2^{-\alpha})\eta\le(1-2^{-\alpha})\beta$. The sample is compared with the snowflaked metric
directly; no rescaling of $S$ is needed.
\end{example}

\begin{remark}\label{rem:CATk}
Example~\ref{ex:CAT0} is not interesting in itself, since $X$ is contractible. It suggests that in CAT($\kappa$) spaces, below a scale depending on
$\kappa$ and the convexity radius, one has $\lambda$-centers for every $\lambda>\frac1{\sqrt2}$, which would improve $\frac1{14}$ in
Example~\ref{ex:KMT} to about $0.086$. We have not proved this.
\end{remark}

\begin{corollary}[Finiteness]\label{cor:finiteness}
Let $\mathcal F$ be a family of compact metric spaces, precompact for the Gromov--Hausdorff distance, each with
$\lambda$-centers below $D_0$, for the same $\lambda$ and $D_0$. Then $\mathcal F$ contains only finitely many
homotopy types.
\end{corollary}
\begin{proof}
Put $\beta:=D_0/2$ and $\eta:=\frac{1-\lambda}{4(1+\lambda)}D_0$. By precompactness there is an $N$ such that every $X\in\mathcal F$ contains a set $A$ of at
most $N$ points with every point of $X$ at distance $\le\eta$ from $A$ (see the discussion before \cite[Definition~7.4.13]{BuragoBuragoIvanov}). The correspondence
$\{(x,a)\in X\times A:d(x,a)\le\eta\}$ has distortion $\le2\eta$, so $X$ and $A$ are $(\eta,R)$-close for every $R$. Since
$2(1+\lambda)\eta=(1-\lambda)\beta$ and $\beta+2\eta=\frac{D_0}{1+\lambda}<D_0$, Corollary~\ref{cor:GH} gives $X\simeq\Ri_\beta(A)$, a simplicial complex
on at most $N$ vertices. There are finitely many such complexes up to isomorphism.
\end{proof}

\begin{remark}[Comparison with Petersen]\label{rem:petersen}
Petersen \cite[Theorem~A]{Petersen1990} proves that two metric spaces of covering dimension $\le n$ that are both LGC$^n(\rho)$
(Definition~\ref{def:LGC}), for the same contractibility function $\rho$, are homotopy equivalent when their Gromov--Hausdorff distance is below some $\eps^*(n,\rho)$; for $\rho(\eps)=\eps$ he gets
$\eps^*\approx R/(32n^2)$. Corollary~B there is the finiteness theorem for precompact families in that class. By the text after Definition~\ref{def:LGC}, complete spaces with
$\lambda$-centers below $D_0$ are LGC, hence LGC$^n$ for every $n$, with a linear $\rho$, so the two settings overlap; the differences are these.
\begin{enumerate}[(i)]
\item \emph{Generality of the class.} LGC is much weaker than having centers. For example, Riemannian $n$-manifolds with sectional curvature $\ge k$, volume
$\ge v$ and diameter $\le D$ are LGC with a common contractibility function, which gives the finiteness theorem of Grove, Petersen and Wu \cite{GPW1990}; we do
not know whether they have centers with uniform constants. Our examples come from upper curvature bounds
(Section~\ref{sec:centers-examples}) and from snowflakes.
\item \emph{The second space.} Petersen needs both spaces in the class. In Corollary~\ref{cor:GH} the space $S$ is arbitrary, for instance a finite
sample, and the conclusion $\Ri_\beta(S)\simeq X$ gives an explicit finite model of $X$.
\item \emph{Dimension.} Petersen's $\eps^*$ and his use of nerves of covers of order $\le n+1$ need a dimension bound. The threshold
$\frac{1-\lambda}4D_0$ of Corollary~\ref{cor:stability} and Corollary~\ref{cor:finiteness} need none.
\item \emph{Extensions.} Petersen's Main Lemma extends maps given on a subpolytope; Proposition~\ref{prop:realize} only extends maps given on vertices,
but canonically, which is all that Vietoris--Rips complexes need.
\item \emph{Hausmann's hypothesis.} Petersen needs nothing of the kind, because LGC spaces of finite dimension are ANRs. Neither do we, for complete
spaces: by Theorem~\ref{thm:hausmann}, centers alone imply $\Ri_\beta(X)\simeq X$ for $0<\beta<D_0$, in any dimension. Complete spaces with
centers are also ANRs (Remark~\ref{rem:ANR}).
\end{enumerate}
\end{remark}

A space with $\lambda$-centers below $D_0$ also has $\lambda'$-centers below $D_0$ for every $\lambda'\in[\lambda,1)$, so the cases of
Corollary~\ref{cor:euclid-simple} apply to every smaller $\lambda$.

\begin{example}[Euclidean metric graphs]\label{ex:euclid-graphs}
Let $G\subset\R^N$ be a compact geodesic subspace such that $(G,d_G^L)$ is a connected finite metric graph whose shortest cycle has length $\ell(G)$. By
Examples~\ref{ex:graphs} and~\ref{ex:graphs-app}, $G$ satisfies the hypotheses of Theorem~\ref{thm:euclid} with $\lambda=\frac12$ and
$D_0=\ell(G)/3$. By Corollary~\ref{cor:euclid-simple}(i), $\Ri^\eps_\beta(S)\simeq G$ whenever
\[
d_H(S,G)<\tfrac1{20}\eps,\qquad \eps\le\beta<\tfrac5{24}\ell(G),\qquad \nu^\eps_{2\beta}(G)\le\tfrac\beta2.
\]
For the branch point of Example~\ref{ex:T-branch}, $\nu^\eps_{2\beta}\le2\eps$, so the last condition holds as soon as $\eps\le\beta/4$.
\end{example}

\begin{example}[Curvature $\le\kappa$; {\cite[Theorem~A]{KMajhiTran2025}}]\label{ex:euclid-KMT}
Let $X\subset\R^N$ be a compact geodesic subspace such that $(X,d_X^L)$ is compact with curvature $\le\kappa$. By Examples~\ref{ex:KMT} and~\ref{ex:KMT-app}, it satisfies
the hypotheses of Theorem~\ref{thm:euclid} with $\lambda=\frac34$ and $D_0=\Delta(X)$. Theorem~\ref{thm:euclid} gives $\Ri^\eps_\beta(S)\simeq X$ whenever
\[
d_H(S,X)<\tfrac12\xi\eps,\qquad \xi\le\tfrac1{14},\qquad \eps\le\beta\le0.87\,\Delta(X),\qquad \nu^\eps_{2\beta}(X)\le\tfrac\beta{13}.
\]
Indeed, as in the proof of Corollary~\ref{cor:euclid-simple}, $a\ge(\frac{13}{14})^2\beta>0.862\,\beta$ and $b\le(1+\frac1{14}+\frac1{13})\beta<1.149\,\beta$, so
$\frac34b<0.862\,\beta$ and $b<0.9997\,\Delta(X)$. This is \cite[Theorem~A]{KMajhiTran2025} with the same range of $\xi$, a comparable range of $\beta$ (there
$\beta<\Delta(X)/(1+2\xi)$), and the shortcut condition in place of $\delta^\eps_{2\xi\beta}(X)\le1+\frac\xi{1+\xi}$. By Remark~\ref{rem:rest-dist} with $R'=2\xi\beta$
and $R=2\beta$, that condition implies $\nu^\eps_{2\beta}(X)\le2\xi\beta$, which is at most $\beta/13$ when $\xi\le\frac1{26}$. The shortcut condition is much weaker: at the
branch point of Example~\ref{ex:T-branch} it holds for $\eps\le\beta/26$, while the ratio condition forces $\eps<\beta/216$.
\end{example}

\begin{example}[CAT(0) subspaces]\label{ex:euclid-CAT0}
If $X\subset\R^N$ is a compact geodesic subspace and $(X,d_X^L)$ is CAT(0), then by Examples~\ref{ex:CAT0} and~\ref{ex:CAT0-app} it has
$\frac1{\sqrt2}$-centers below every $D_0$ and $\Ri_\beta(X)\simeq X$ for every $\beta>0$. So the conditions of Example~\ref{ex:euclid-KMT} apply with $\Delta(X)$
replaced by any $D_0$: $\Ri^\eps_\beta(S)\simeq X$ (that is, $\simeq\mathrm{pt}$) whenever $d_H(S,X)<\frac12\xi\eps$, $\xi\le\frac1{14}$, $\eps\le\beta$ and
$\nu^\eps_{2\beta}(X)\le\beta/13$.
\end{example}

\section{Samples inside the space}\label{sec:subset}

When the sample is a subset of $X$ with the restricted metric, the constant improves.

\begin{theorem}\label{thm:subset}
Let $X$ be as in Theorem~\ref{thm:main}, and let $A\subset X$ carry the restricted metric. Suppose every point of $X$ is at distance $\le\eta$ from
$A$, where $\eta>0$,
\[
2\eta\le(1-\lambda)\,\beta\qquad\text{and}\qquad\beta+2\eta<D_0.
\]
Then $\Ri_\beta(A)\simeq X$.
\end{theorem}
\begin{proof}
Put $a:=\beta-2\eta>0$ and $b:=\beta+2\eta$. Choose $\Phi:X\to A$ with $d(x,\Phi(x))\le\eta$, and $\Phi(y)=y$ for $y\in A$. If $d(x,x')\le a$, then
$d(\Phi(x),\Phi(x'))\le a+2\eta=\beta$; so $\Phi:\Ri_a(X)\to\Ri_\beta(A)$ is simplicial, and so is the inclusion $\Ri_\beta(A)\to\Ri_b(X)$. Since $0<a\le b<D_0$,
$\Ri_a(X)\simeq X$ by Proposition~\ref{prop:inclusions} and the hypothesis on $X$.

\emph{Left inverse.} For a simplex of $\Ri_a(X)$ with vertices $x,x'$, $d(x,\Phi(x'))\le a+\eta\le b$. So $\Phi$, followed by the inclusion, is contiguous
to the inclusion $\Ri_a(X)\to\Ri_b(X)$, which is a homotopy equivalence by Proposition~\ref{prop:inclusions}.

\emph{Right inverse.} A simplex $\sigma$ of $\Ri_\beta(A)$ is a subset of $X$ with $\diam(\sigma)\le\beta<D_0$. Put $F(\sigma):=c(\sigma)$.
\begin{enumerate}[(i)]
\item If $\sigma'\subset\sigma$, then $d(c(\sigma'),c(\sigma))\le\lambda\beta\le a$. So $F:\operatorname{sd}\Ri_\beta(A)\to\Ri_a(X)$ is simplicial.
\item For $y\in\sigma$, $d(\Phi(c(\sigma)),y)\le\eta+\lambda\beta\le\beta$. So $\sigma\cup\{\Phi(F(\sigma))\}$ is a simplex of $\Ri_\beta(A)$.
\end{enumerate}
By Lemma~\ref{lem:barycenter-map} with $f=\mathrm{id}$ and $g=\Phi\circ F$, $|\Phi|\circ|F|\simeq\mathrm{id}$. So $|\Phi|$ is a homotopy equivalence, and
$\Ri_\beta(A)\simeq\Ri_a(X)\simeq X$.
\end{proof}

\begin{remark}\label{rem:subset-constants}
For a subset the condition is $\eta\le\frac{1-\lambda}2\beta$; for a sample that is only $(\eta,R)$-close (Corollary~\ref{cor:GH}) it is
$\eta\le\frac{1-\lambda}{2(1+\lambda)}\beta$. The difference: here the center is taken of $\sigma$ itself, of diameter $\le\beta$, instead of a matched set
of diameter up to $\beta+2\eta$. In the examples:
\begin{itemize}
\item metric graphs ($\lambda=\frac12$): $\eta\le\beta/4$ instead of $\beta/6$;
\item curvature $\le\kappa$ ($\lambda=\frac34$): $\eta\le\beta/8$ instead of $\beta/14$.
\end{itemize}
\end{remark}

\appendix
\section{Proof of Proposition~\ref{prop:paths}}\label{app:paths}
\begin{proof}[Proof of Proposition~\ref{prop:paths}]
Put $\gamma(0):=x$, $\gamma(1):=y$ and, by induction on $k\ge0$,
\[
\gamma\bigl(\tfrac{2j+1}{2^{k+1}}\bigr):=c\bigl(\bigl\{\gamma\bigl(\tfrac j{2^k}\bigr),\gamma\bigl(\tfrac{j+1}{2^k}\bigr)\bigr\}\bigr),\qquad0\le j<2^k.
\]
Call $j/2^k$ and $(j+1)/2^k$ \emph{neighbours at level $k$}. \emph{The values of $\gamma$ at neighbours at level $k$ are at distance $\le\lambda^kD$.}
For $k=0$ this is the definition of $D$. Neighbours at level $k+1$ are a point $u=j/2^k$ and the midpoint $m$ of $u$ and a neighbour $u'$ of $u$ at
level $k$. Since $\gamma(m)$ is the center of $\{\gamma(u),\gamma(u')\}$, a set of diameter $\le\lambda^kD<D_0$,
Definition~\ref{def:centers}~(1) gives $d(\gamma(m),\gamma(u))\le\lambda^{k+1}D$. In particular all centers used are defined.

For a dyadic rational $t$ put $t_i:=\lfloor2^it\rfloor/2^i$. Then $t_i$ and $t_{i+1}$ are equal or neighbours at level $i+1$, and $t_i=t$ for large
$i$, so
\[
d(\gamma(t),\gamma(t_k))\le\sum_{i>k}\lambda^iD=\frac{\lambda^{k+1}}{1-\lambda}\,D\qquad\text{for all }k\ge0.
\]
Let $s<t$ be dyadic rationals and $k\ge0$ with $2^{-k-1}\le t-s<2^{-k}$. Then $s_k$ and $t_k$ are equal or neighbours at level $k$, so
\[
d(\gamma(s),\gamma(t))\le\frac{2\lambda^{k+1}}{1-\lambda}\,D+\lambda^kD=\frac{1+\lambda}{1-\lambda}\,\lambda^kD
\le\frac{(1+\lambda)D}{\lambda(1-\lambda)}\,(t-s)^\theta,
\]
because $\lambda^k=2^{-k\theta}\le\lambda^{-1}(t-s)^\theta$. The only other case is $s=0$, $t=1$, where the distance is $D$. So the first bound of
the proposition holds on the dyadic rationals, and, $X$ being complete, $\gamma$ extends to a path from $x$ to $y$ with the same bound. For dyadic
$t<1$ the second bound is the first display with $k=0$, since $t_0=0$; for $t=1$ it holds because $d(x,y)=D\le\lambda D/(1-\lambda)$, as
$\lambda\ge\frac12$; it holds for all $t$ by continuity.
\end{proof}

\section*{Acknowledgments}
Agentic AI tools (Claude, Anthropic) were used in
developing and checking the arguments and in preparing the manuscript; the author is responsible for its content.

\end{document}